\documentclass[11pt]{article}
\usepackage[T1]{fontenc}
\usepackage{lmodern}
\usepackage[a4paper,margin=28mm]{geometry}
\usepackage{amsmath,amssymb,amsthm}
\usepackage{microtype}
\usepackage{needspace}
\usepackage{xcolor}
\usepackage[colorlinks=true,linkcolor=blue,citecolor=blue,urlcolor=blue]{hyperref}

\allowdisplaybreaks[4]
\numberwithin{equation}{section}
\newtheorem{theorem}{Theorem}[section]
\newtheorem{conjecture}[theorem]{Conjecture}
\newtheorem{lemma}[theorem]{Lemma}
\newtheorem{proposition}[theorem]{Proposition}
\newtheorem{corollary}[theorem]{Corollary}
\newtheorem{remark}[theorem]{Remark}

\newcommand{\CT}{\mathop{\mathrm{CT}}\limits}
\newcommand{\x}{\boldsymbol{x}}
\title{Refined and signed enumeration of column-strict plane~partitions with column-dependent bounds}
\author{Guoce Xin $^a$ and Chen Zhang $^{b,*}$ \\[2mm]
{\small $^a$ School of Mathematical Sciences, Capital Normal University, }\\[-0.8ex]
{\small Beijing 100048, PR China}\\
{\small $^b$ Center for Combinatorics, LPMC, Nankai University,}\\[-0.8ex]
{\small Tianjin 300071, PR China}\\
{\small Email addresses: guoce\_xin@163.com (G. Xin), ch\_enz@163.com (C. Zhang)}\\[1.2ex]
$^*$ Corresponding author
}
\date{\today}

\begin{document}
\maketitle
\begin{abstract}
In this paper, we prove several conjectures of Ishikawa on column-strict plane partitions with at most $n$ columns and with each entry in column $j$ at most $n+m-j$. For $m=0$, we evaluate the generating polynomials for plane partitions whose rows have even length in terms of the refined enumeration of vertically symmetric alternating sign matrices. We also prove the sixth conjecture of Mills, Robbins and Rumsey by evaluating a determinant introduced by Ishikawa. For $m\ge1$, we derive a general determinant formula for signed enumeration, whose special cases $m=2,4$ prove two further identities conjectured by Ishikawa.
\end{abstract}



\section{Introduction}
A \emph{plane partition} is an array $\pi=(\pi_{ij})_{i,j \ge 1}$ of nonnegative integers such that $\pi$ has finite support (i.e., finitely many nonzero entries) and is weakly decreasing in rows and columns, that is,
\[
 \pi_{ij}\ge\pi_{i,j+1},\qquad
 \pi_{ij}\ge\pi_{i+1,j}.
\]
If $\sum \pi_{ij} = n$, then we write $|\pi| = n$ and say $\pi$ is a plane partition of $n$. When writing examples of plane partitions, the $0$'s (or all but finitely many $0$'s) are suppressed. A plane partition is \emph{column-strict} if the nonzero entries decrease strictly down each column. See \cite[Section~7.20]{Stanley2023} for details.

We consider the following families of column-strict plane partitions. For integers $n\ge1$ and $m\ge0$, let $\mathcal P_{n,m}$ be the set of column-strict plane partitions with at most $n$ columns and with
every part in column $j$ at most $n+m-j$. In particular, the empty plane partition is included in $\mathcal P_{n,m}$. Write $\mathcal P_n:=\mathcal P_{n,0}$. Let $\mathcal P_n^R$ be the subset consisting of plane partitions in $\mathcal P_n$ whose rows have even length.

The set $\mathcal P_n$ is in bijection with the totally symmetric self-complementary plane partitions (TSSCPPs) in a $2n\times2n\times2n$ box \cite[Theorem~3.5]{IshikawaI}. See \cite{MRR1986} for the detailed meaning of TSSCPP. Ishikawa \cite{IshikawaI,IshikawaII} developed Pfaffian and constant term expressions for the generating functions of $\mathcal P_{n,m}$ and the corresponding classes of TSSCPPs to prove several conjectures of Mills, Robbins and Rumsey \cite{MRR1986}. Ishikawa also reduced the sixth conjecture of Mills, Robbins and Rumsey to a conjectured identity \cite[Conjecture~7.9(i)]{IshikawaII} and proposed additional conjectures on refined enumeration of $\mathcal P_n^R$ and signed enumeration of $\mathcal P_{n,m}$.

In this paper, we first prove the determinant identity in \cite[Conjecture~7.9(i)]{IshikawaII}; this establishes the sixth conjecture of Mills, Robbins and Rumsey (Corollary~\ref{cor:MRR-six}). We then prove Conjecture~4.2 of \cite{IshikawaI} on the refined enumeration of $\mathcal P_n^R$. Finally, we derive a general determinant formula for signed enumeration of $\mathcal P_{n,m}$ (Theorem~\ref{thm:signed-determinant}); the cases $m=2,4$ yield the two identities conjectured in \cite[equations~(7.21) and (7.22)]{IshikawaI}.

To state the first two results, we use vertically symmetric alternating sign matrices. An \emph{alternating sign matrix} (ASM) is a square matrix with entries in $\{0,1,-1\}$ whose nonzero entries in each row and column alternate in sign and begin and end with $1$. An ASM $A=(a_{ij})_{n \times n}$ is said to be a \emph{vertically symmetric alternating sign matrix} (VSASM) if it satisfies $a_{ij}=a_{i,n+1-j}$. Let $\mathrm{ASM}_n$ and $\mathrm{VSASM}_n$ be the sets of ASMs and VSASMs of order $n$, respectively.

Let $v_m := |\mathrm{VSASM}_{2m+1}|$. In 2002, Kuperberg \cite[Theorem~2]{Kuperberg2002} obtained an explicit formula for $v_m$. In 2004, Razumov and Stroganov \cite[Corollary~21]{RazumovStroganov2004} rewrote Kuperberg's formula in the following form:
\begin{equation}\label{eq:VS-number}
 v_m=2^{-m}\prod_{j=1}^m
       \frac{(6j-2)!(2j-1)!}{(4j-2)!(4j-1)!}.
\end{equation}

In particular, $v_0=1$. The first and last columns and rows of an ASM each contain exactly one $1$ and all their other entries are $0$. For $m\ge1$, every $A = (a_{ij}) \in\mathrm{VSASM}_{2m+1}$ satisfies $a_{1,m+1} = a_{2m+1,m+1} = 1$. Hence $a_{11}=a_{2m+1,1}=0$. Let $\rho(A)$ denote the row index of the unique $1$ in the first column of $A \in\mathrm{VSASM}_{2m+1}$. We must have $2\le\rho(A)\le2m$. Thus
\begin{equation}\label{eq:VS-combinatorial}
 V_m(t) := \sum_{A\in\mathrm{VSASM}_{2m+1}}t^{\rho(A)-2}
\end{equation}
is a polynomial of degree at most $2m-2$. In particular, $V_m(1)=v_m$. Let $A^*$ be the matrix obtained from $A$ by reversing the order of the rows. This defines an involution $A\mapsto A^*$ on $\mathrm{VSASM}_{2m+1}$. Clearly $\rho(A)=2m+2-\rho(A^*)$. Thus
\begin{equation}\label{eq:VS-reciprocity}
\begin{aligned}
 V_m(t) &= \sum_{A\in\mathrm{VSASM}_{2m+1}}t^{2m-2-(\rho(A^*)-2)} \\
 &= t^{2m-2} \sum_{A^*\in\mathrm{VSASM}_{2m+1}}(t^{-1})^{\rho(A^*)-2} = t^{2m-2} V_m(t^{-1}).
\end{aligned}
\end{equation}
Razumov and Stroganov \cite[Corollary~21]{RazumovStroganov2004} also proved that
\begin{equation}\label{eq:VS-refinement}
 V_m(t)=\frac{v_{m-1}}{(4m-2)!}
 \sum_{j=0}^{2m-2}t^j\sum_{k=0}^j(-1)^{j-k}
 \frac{(2m+k-1)!(4m-k-2)!}{k!(2m-k-1)!}.
\end{equation}

The polynomial $V_r(t)$ occurs in Ishikawa's conjectured evaluation of the following determinant \cite[equation~(7.14)]{IshikawaII}. Let $R_r^{\mathrm o}(t) = (R_{ij}^{\mathrm o})_{0 \le i, j \le r-1}$ be the $r \times r$ matrix with entries
\begin{equation}\label{eq:Ishikawa-matrix}
 R_{ij}^{\mathrm o}=\binom{i+j-1}{2i-j}(1+t^2)+\left[\binom{i+j-1}{2i-j-1} + \binom{i+j-1}{2i-j+1}\right]t,
\end{equation}
if $(i,j) \neq (0,0), (0,1)$ and $R_{0,0}^{\mathrm o}=R_{0,1}^{\mathrm o}=1$.

\begin{conjecture}[{\cite[Conjecture~7.9(i)]{IshikawaII}}]
\label{conj:Ishikawa-determinant}
For $r\ge1$, $\det R_r^{\mathrm o}(t)=V_r(t)$.
\end{conjecture}

To state the refinement of $\mathcal P_n^R$, we use the following statistic on $\mathcal P_n$. A part of $\pi\in\mathcal P_n$ in column $j$ is \emph{saturated} if it equals $n-j$. For $1\le r\le n$, denote
\begin{equation}\label{eq:Ur-definition}
 \bar U_r(\pi) :=\#\{(i,j):\pi_{ij}=r\} +\#\{1\le k<r:\pi_{1,n-k}=k\}.
\end{equation}
Since columns are strictly decreasing, every saturated part lies in the first row. Thus $\bar U_r$ counts the parts equal to $r$ and the saturated parts smaller than $r$. For example, let $\pi=\bigl(\begin{smallmatrix}3&1\\2&\end{smallmatrix}\bigr)\in\mathcal P_4$. Then $\bar U_3(\pi)=1$, since $\pi$ has one part equal to $3$ and no saturated parts smaller than $3$.

\begin{conjecture}[{\cite[Conjecture~4.2]{IshikawaI}}]
\label{conj:even-row-refinement}
For $n\ge1$ and $1\le r\le n$,
\[
 \sum_{\pi\in\mathcal P_n^R}t^{\bar U_r(\pi)}
 =\begin{cases}
 v_mV_m(t),&\mbox{if } n=2m,\\
 v_mV_{m+1}(t),&\mbox{if } n=2m+1.
 \end{cases}
\]
\end{conjecture}

Now, we consider the signed enumeration of $\mathcal P_{n,m}$. Denote
\[
 E_{n,m} := \sum_{\pi\in\mathcal P_{n,m}}(-1)^{|\pi|}.
\]
Thus $E_{n,m}$ is the number of plane partitions with even sum of parts minus the number with odd sum. Set $E_{0,m}=1$ for the empty plane partition. Ishikawa conjectured the following two identities.
\begin{conjecture}[{\cite[equations~(7.21) and (7.22)]{IshikawaI}}]
\label{conj:signed}
For $n\ge1$,
\begin{equation}\label{eq:signed-two}
 E_{n,2}=\begin{cases}
 \displaystyle 3^r\prod_{i=0}^{r-1}
 \frac{(6i+4)!(3i+5)!(2i+1)!(2i+3)!(i+1)!}
 {(4i+3)!(4i+6)!(3i+3)!(2i)!(i+2)!},&\mbox{if } n=2r,\\[3mm]
 0,&\mbox{if } n \text{ is odd},
 \end{cases}
\end{equation}
and
\begin{equation}\label{eq:signed-four}
 E_{n,4}=E_{n+2,2}.
\end{equation}
\end{conjecture}

We prove the following general formula, which implies Conjecture~\ref{conj:signed}.
\begin{theorem}\label{thm:signed-determinant}
For $m\ge1$ and $r\ge0$,
\[
 E_{2r+1,m}=0,\qquad
 E_{2r,m}=\det\left(
 \binom{a+b+m}{2a-b+\lceil m/2\rceil-1}
 \right)_{0\le a,b\le r-1}.
\]
\end{theorem}

The paper is organized as follows. Section~\ref{sec:preliminaries} provides Pfaffian formulas and Hankel determinant transforms and evaluations needed in the proofs; it also proves a Pfaffian formula for sums of minors used in Section~\ref{sec:signed}. In Section~\ref{sec:Ishikawa-determinant}, we use the Hankel determinant evaluations to prove Conjecture~\ref{conj:Ishikawa-determinant} and obtain Corollary~\ref{cor:MRR-six}. In Section~\ref{sec:factorization}, we use the Pfaffian and Hankel determinant representations to prove Conjecture~\ref{conj:even-row-refinement}. In Section~\ref{sec:signed}, we prove Theorem~\ref{thm:signed-determinant} and apply it to establish Conjecture~\ref{conj:signed}.

\section{Preliminaries}\label{sec:preliminaries}

Subsection~\ref{sec:constant-term} expresses the generating polynomial $\sum_{\pi\in\mathcal P_n^R}t^{\bar U_r(\pi)}$ as a Pfaffian. This representation is used in Section~\ref{sec:factorization} to prove Conjecture~\ref{conj:even-row-refinement}. We also prove a Pfaffian formula for sums of minors, which is used in the proof of Theorem~\ref{thm:signed-determinant}. Subsection~\ref{sec:hankel} establishes the Hankel determinant representations of $V_m(t)$ and $v_m$ used in Sections~\ref{sec:Ishikawa-determinant} and~\ref{sec:factorization}.

\subsection{Pfaffian formulas}\label{sec:constant-term}

Cayley \cite{Cayley1852} introduced the term \emph{Pfaffian}. For a skew-symmetric matrix $K=(K_{ij})_{1\le i,j\le2s}$, its Pfaffian is defined by
\[
 \operatorname{Pf}K
 =\sum_{\substack{\{i_1,j_1,\ldots,i_s,j_s\}=\{1,\ldots,2s\} \\ i_1<i_2<\cdots<i_s \\ i_r<j_r\ (1\le r\le s)}}
   \operatorname{sgn}(i_1,j_1,\ldots,i_s,j_s) K_{i_1j_1}\cdots K_{i_sj_s},
\]
where $\operatorname{sgn}(\sigma)$ denotes the sign of a permutation $\sigma$.
For instance, $ \operatorname{Pf} (K_{ij})_{1\le i,j\le 4} = K_{12} K_{34} - K_{13} K_{24} + K_{14} K_{23}$. In particular, $\operatorname{Pf}()=1$ for the empty matrix. For every skew-symmetric matrix $K$ of even order, Cayley \cite{Cayley1849} proved that $\det K=(\operatorname{Pf}K)^2$.

The well-known Cauchy--Binet formula for determinants has the following Pfaffian analogue.
\begin{lemma}[{\cite[Theorem~1.1]{IshikawaWakayama1995RIMS}}]\label{lem:IW-minor-summation}
Let $n\le N$ with $n$ even, let $T$ be an $n\times N$ matrix, and let $B$ be an $N\times N$ skew-symmetric matrix. Then
\begin{equation}\label{eq:IW-minor-summation}
 \operatorname{Pf}(TBT^T)=\sum_{\substack{J\subseteq\{1,\ldots,N\}\\ |J|=n}}
       \det(T_J)\operatorname{Pf}(B_J),
\end{equation}
where $T_J$ is the submatrix of $T$ on columns $J$ and $B_J$ is the principal submatrix of $B$ on $J$, with indices taken in increasing order. In particular, for any skew-symmetric matrix $K$ of even order and any square matrix $P$ of the same order,
\begin{equation}\label{eq:Ish1995}
 \operatorname{Pf}(PKP^T)=\det(P)\operatorname{Pf}(K).
\end{equation}
\end{lemma}

Schur's Pfaffian identity \cite{Schur1911} states that
\[
 \operatorname{Pf}\left(\frac{z_j-z_i}{z_j+z_i}\right)_{1\le i,j\le2s}
 =\prod_{1\le i<j\le2s}\frac{z_j-z_i}{z_j+z_i}.
\]
We need the following equivalent form
\begin{equation}\label{eq:Schur-Pfaffian}
\Xi(x_1,\dots, x_{2s}):=\operatorname{Pf}\left(\frac{x_j-x_i}{1-x_ix_j}\right)_{1\le i,j\le2s}
 = \prod_{1\le i<j\le2s}\frac{x_j-x_i}{1-x_ix_j},
\end{equation}
which is obtained by letting $z_i = (1+x_i)/(1-x_i)$, with
$(z_j-z_i)/(z_j+z_i)=(x_j-x_i)/(1-x_ix_j)$.
In particular, $\Xi$ is antisymmetric:
\[
\Xi(x_{\mathfrak s(1)},\ldots,x_{\mathfrak s(2s)})
=\operatorname{sgn}(\mathfrak s)\Xi(x_1,\ldots,x_{2s})
\]
for every $\mathfrak s\in\mathfrak S_{2s}$.

Throughout the paper, we work in the ring of formal Laurent series
$\mathbb{C}((x_1,\dots, x_n))= \mathbb{C}[[x_1,\dots, x_n]][x_1^{-1},\dots, x_n^{-1}]$. The constant term operator is naturally defined by
\[
\CT_{x_1, x_2, \dots, x_n} \sum_{i_1, i_2, \dots, i_n} a_{i_1,i_2,\dots,i_n} x_1^{i_1} x_2^{i_2} \cdots x_n^{i_n} := a_{0,0,\dots,0}.
\]
Thus permuting variables does not change the constant term.

For polynomials $f(z)$ and $h(z)$, define
\begin{equation}\label{eq:pair-double-CT1}
 \kappa(f,h) := \CT_z (z-z^{-1}) f(z) h(z^{-1}).
\end{equation}
By writing $f(z) = \sum_{a\ge0} f_a z^a$ and $h(z) = \sum_{b\ge0} h_b z^b$, and expanding $(1-xy)^{-1}$ as $\sum_{k\ge0}x^ky^k$, we obtain
\begin{equation}\label{eq:pair-double-CT}
 \kappa(f,h) = \sum_{k\ge0}(f_kh_{k+1}-f_{k+1}h_k)
 =\CT_{x,y}\frac{y-x}{1-xy}f(x^{-1})h(y^{-1}).
\end{equation}
In particular, $\kappa(h,f)=-\kappa(f,h)$.

\begin{lemma}\label{lem:pair-CT}
Let $f_0(z),\ldots,f_{2s-1}(z)$ be polynomials. Then
\begin{equation}\label{eq:pair-CT}
 \frac1{(2s)!} \CT_{\x}\det(f_{i-1}(x_j^{-1}))_{1\le i,j\le2s} \prod_{1 \le i < j \le 2s}
 \frac{x_j-x_i}{1-x_ix_j} = \operatorname{Pf}(\kappa(f_i,f_j))_{0\le i,j\le 2s-1},
\end{equation}
where $\x := (x_1, x_2, \dots, x_{2s})$.
\end{lemma}

\begin{proof}
By the definition of a determinant, we have
\[
 \det(f_{i-1}(x_j^{-1}))_{1\le i,j\le2s}
 =\sum_{\mathfrak{s} \in \mathfrak{S}_{2s}}\operatorname{sgn}(\mathfrak{s})
   \prod_{i=1}^{2s}f_{i-1}(x_{\mathfrak{s}(i)}^{-1}).
\]
Since $\Xi$ is antisymmetric, under the variable substitution $x_{\mathfrak{s}(i)}\mapsto x_i$ for all $i$, $\Xi(\x)$ is multiplied by $\operatorname{sgn}(\mathfrak{s})$. As permuting variables does not change the constant term, and $\operatorname{sgn}(\mathfrak{s})^2=1$, every permutation contributes equally. Therefore the left-hand side of \eqref{eq:pair-CT} can be written as
\begin{equation}\label{eq:lem2-1step1}
\begin{aligned}
\frac1{(2s)!} \CT_{\x} \Xi(\x) \det(f_{i-1}(x_j^{-1}))_{1\le i,j\le2s}
&= \frac1{(2s)!} \sum_{\mathfrak{s} \in \mathfrak{S}_{2s}} \operatorname{sgn}(\mathfrak{s})
   \CT_{\x} \Xi(\x)
   \prod_{i=1}^{2s} f_{i-1}(x_{\mathfrak{s}(i)}^{-1}) \\
&= \frac1{(2s)!} \sum_{\mathfrak{s} \in \mathfrak{S}_{2s}}
   \CT_{\x} \Xi(\x) \prod_{i=1}^{2s}f_{i-1}(x_i^{-1}) \\
&= \CT_{\x} \Xi(\x) \prod_{i=1}^{2s}f_{i-1}(x_i^{-1}).
\end{aligned}
\end{equation}

By \eqref{eq:Schur-Pfaffian}, we can further write
\begin{align*}
 & \quad \CT_{\x} \Xi(\x) \prod_{i=1}^{2s}f_{i-1}(x_i^{-1}) \\
 &= \CT_{\x} \operatorname{Pf} \left(\frac{x_j-x_i}{1-x_ix_j}\right)_{1\le i,j\le2s} \prod_{i=1}^{2s}f_{i-1}(x_i^{-1}) \\
 &= \sum_{\substack{\{i_1,j_1,\ldots,i_s,j_s\}=\{1,\ldots,2s\} \\ i_1<\cdots<i_s \\ i_r<j_r\ (1\le r\le s)}}
   \operatorname{sgn}(i_1,j_1,\ldots,i_s,j_s) \CT_{\x}\prod_{r=1}^s \left(\frac{x_{j_r}-x_{i_r}}{1-x_{i_r}x_{j_r}} f_{i_r-1}(x_{i_r}^{-1})f_{j_r-1}(x_{j_r}^{-1})\right)\\
 &= \sum_{\substack{\{i_1,j_1,\ldots,i_s,j_s\}=\{1,\ldots,2s\} \\ i_1<\cdots<i_s \\ i_r<j_r\ (1\le r\le s)}}
   \operatorname{sgn}(i_1,j_1,\ldots,i_s,j_s) \prod_{r=1}^s \left(\CT_{x_{i_r},x_{j_r}} \frac{x_{j_r}-x_{i_r}}{1-x_{i_r}x_{j_r}} f_{i_r-1}(x_{i_r}^{-1})f_{j_r-1}(x_{j_r}^{-1})\right)\\
 &= \sum_{\substack{\{i_1,j_1,\ldots,i_s,j_s\}=\{1,\ldots,2s\} \\ i_1<\cdots<i_s \\ i_r<j_r\ (1\le r\le s)}}
   \operatorname{sgn}(i_1,j_1,\ldots,i_s,j_s) \prod_{r=1}^s\kappa(f_{i_r-1},f_{j_r-1}) \qquad \qquad \text{(by \eqref{eq:pair-double-CT})}\\
 &= \operatorname{Pf}(\kappa(f_i,f_j))_{0\le i,j\le 2s-1}.
\end{align*}
This completes the proof.
\end{proof}

Recall $\bar U_r(\pi)$ as defined in \eqref{eq:Ur-definition}. Let $h_0(z;t)=1$ and $h_i(z;t)=(1+z)^{i-1}(1+tz)$ for $i\ge1$. Ishikawa \cite[Corollary~8.3(iii)]{IshikawaI} proved that
\begin{equation}\label{eq:even-row-CT}
 \sum_{\pi\in\mathcal P_n^R}t^{\bar U_r(\pi)}
 =\CT_{x_1,\ldots,x_n} \prod_{i=1}^n h_{n-i}(x_i^{-1};t) \prod_{1 \le i<j \le n} \frac{1-x_j/x_i}{1-x_i x_j}.
\end{equation}
By Lemma~\ref{lem:pair-CT}, we can convert the above constant term formula into Pfaffians.

\begin{proposition}\label{prop:even-row-Pf}
Let
\begin{equation}\label{eq:even-row-f}
f_i(z) = \begin{cases}
           1, & \mbox{if } i=0, \\
           z^i(1+z)^{i-1}(1+tz), & \mbox{if } i \ge 1.
         \end{cases}
\end{equation}
Then for $n\ge1$ and $1\le r\le n$, we have
\[
 \sum_{\pi\in\mathcal P_n^R}t^{\bar U_r(\pi)}
 =\begin{cases}
  \operatorname{Pf}(\kappa(f_i,f_j))_{0\le i,j\le n-1},&\text{if } n\text{ is even},\\
  \operatorname{Pf}(\kappa(f_i,f_j))_{1\le i,j\le n-1},&\text{if } n\text{ is odd}
 \end{cases}
\]
In particular, the Pfaffian for $n=1$ is empty and equals $1$.
\end{proposition}
\begin{proof}
We first consider the case where $n$ is even. Since $f_i(z)=z^ih_i(z;t)$
for all $i\ge0$ (including $i=0$), we have
\[
 \prod_{1\le i<j \le n}(1-x_j/x_i)\prod_{i=1}^n h_{n-i}(x_i^{-1};t)
 =\prod_{1\le i<j \le n}(x_i-x_j)\prod_{i=1}^n f_{n-i}(x_i^{-1}).
\]
Then we can write \eqref{eq:even-row-CT} as follows:
\[
 \begin{aligned}
 \sum_{\pi\in\mathcal P_n^R}t^{\bar U_r(\pi)}
 &=\CT_{x_1,\ldots,x_n} \prod_{i=1}^n f_{n-i}(x_i^{-1}) \prod_{1\le i<j\le n}\frac{x_i-x_j}{1-x_ix_j} \\
 &=\frac1{n!}\CT_{x_1,\ldots,x_n} \det(f_{n-i}(x_j^{-1}))_{1\le i,j\le n} \prod_{1\le i<j\le n}\frac{x_i-x_j}{1-x_ix_j} & & \qquad \text{(by \eqref{eq:lem2-1step1})} \\
 &=\frac1{n!}\CT_{x_1,\ldots,x_n} \det(f_{i-1}(x_j^{-1}))_{1\le i,j\le n} \prod_{1\le i<j\le n}\frac{x_j-x_i}{1-x_ix_j} \\
 &=\operatorname{Pf}(\kappa(f_i,f_j))_{0\le i,j\le n-1} & & \qquad \text{(by \eqref{eq:pair-CT})},
 \end{aligned}
\]
where the third equality holds because the determinant $\det(f_{i-1}(x_j^{-1}))_{1\le i,j\le n}$ can be obtained from $\det(f_{n-i}(x_j^{-1}))_{1\le i,j\le n}$ by reversing rows, which implies that
\begin{align*}
\det(f_{n-i}(x_j^{-1}))_{1\le i,j\le n} \prod_{1\le i<j\le n} (x_i - x_j) &= (-1)^{\binom n2} \det(f_{i-1}(x_j^{-1}))_{1\le i,j\le n} \prod_{1\le i<j\le n} (x_i - x_j) \\
&= \det(f_{i-1}(x_j^{-1}))_{1\le i,j\le n} \prod_{1\le i<j\le n} (x_j - x_i).
\end{align*}

Next consider the case where $n$ is odd. Then $n-1$ is even. Since $h_0=1$ and
\[
\prod_{i=1}^{n-1}\frac{1-x_n/x_i}{1-x_ix_n}
\]
is a power series in $x_n$ with constant term $1$, eliminating $x_n$ in \eqref{eq:even-row-CT} gives
\[
\sum_{\pi\in\mathcal P_n^R}t^{\bar U_r(\pi)}
=\CT_{x_1,\ldots,x_{n-1}}
 \prod_{i=1}^{n-1} h_{n-i}(x_i^{-1};t)
 \prod_{1 \le i<j \le n-1} \frac{1-x_j/x_i}{1-x_i x_j}.
\]

Let $g_{i-1}(z) = f_i(z)/z$ for $i \ge 1$. Then $g_{i-1}(z)=z^{i-1}h_i(z;t)$, so the same argument as in the even case yields
\[
 \sum_{\pi\in\mathcal P_n^R}t^{\bar U_r(\pi)}
 =\CT_{x_1,\ldots,x_{n-1}}
  \prod_{i=1}^{n-1} g_{(n-1)-i}(x_i^{-1})
  \prod_{1\le i<j\le n-1} \frac{x_i-x_j}{1-x_ix_j}
 =\operatorname{Pf}\bigl(\kappa(g_i,g_j)\bigr)_{0\le i,j\le n-2}.
\]
Finally, by the definition of $\kappa$,
\[
\kappa(g_{i-1},g_{j-1})
=\CT_z(z-z^{-1})\frac{f_i(z)}z\cdot z f_j(z^{-1})
=\kappa(f_i,f_j).
\]
This completes the proof.
\end{proof}

For polynomials $f$ and $h$, define
\begin{equation}\label{eq:L-definition}
 L(f,h)=\sum_{i<j}[x^iy^j]\bigl(f(x)h(y)-f(y)h(x)\bigr).
\end{equation}

The following application of Lemma~\ref{lem:IW-minor-summation} will be used in Section~\ref{sec:signed}.

\begin{lemma}\label{lem:minor-sum}
For integers $n$ and $N$ with $1\le n\le N+1$, let $f_0(y),\ldots,f_{n-1}(y)$ be polynomials of degree at most $N$. Then
\[
 \sum_{0\le j_0<\cdots<j_{n-1}\le N}
 \det\bigl([y^{j_k}]f_i(y)\bigr)_{0\le i,k\le n-1}
 =\begin{cases}
 \operatorname{Pf}K,&\text{if } n\text{ is even},\\[1mm]
 \displaystyle\operatorname{Pf}
 \begin{pmatrix}K&\boldsymbol\ell\\-\boldsymbol\ell^T&0\end{pmatrix},
 &\text{if } n\text{ is odd},
 \end{cases}
\]
where $K = (L(f_i,f_j))_{0\le i,j\le n-1}$ and $\boldsymbol\ell = (f_0(1),\ldots,f_{n-1}(1))^T$.
\end{lemma}
\begin{proof}
Let $\mathsf F$ be the $n\times(N+1)$ matrix with entries $\mathsf F_{ij}=[y^j]f_i(y)$ for $0\le i\le n-1$ and $0\le j\le N$, and $S = (s_{ij})_{0\le i,j \le N}$ be the skew-symmetric matrix with $s_{ij}=1$ for $i < j$.
By the definition of $L$,
\[
 K_{ij}=\sum_{0\le a<b\le N}
       (\mathsf F_{ia}\mathsf F_{jb}-\mathsf F_{ib}\mathsf F_{ja})
       =(\mathsf F S\mathsf F^T)_{ij}.
\]

For $J = \{j_0 < j_1 < \dots < j_{n-1}\}\subseteq\{0,\ldots,N\}$, let $\mathsf F_J = (\mathsf F_{i,j_k})_{0\le i,k\le n-1}$ and $S_J = (S_{j_l,j_k})_{0\le l,k\le n-1}$ be the submatrices of $\mathsf F$ and $S$, respectively.

We claim that $\operatorname{Pf}(S_J)=1$ whenever $|J|=n$ is even. Indeed, $S_J$ has the same structure as $S$: all its entries above the diagonal are $1$. It is sufficient to show that $\operatorname{Pf}(S^{(2s)})=1$, where $S^{(2s)}$ denotes the matrix $S$ of order $2s$. We prove this assertion by induction on $s$. The case $s=0$ follows from the fact that the empty Pfaffian is $1$. For $s\ge1$, let $P$ be the matrix whose columns are $e_0,e_1$ and $e_j+e_0-e_1$ for $2\le j\le2s-1$, where the $e_j$ are the standard unit vectors. Then
\[
 P^T S^{(2s)}P=
 \begin{pmatrix}
  0&1\\-1&0\ & ~ \\
  ~ & &S^{(2s-2)}
 \end{pmatrix}.
\]
Since $\det P=1$, we obtain
\[
\operatorname{Pf}(S^{(2s)}) = (\det P)\operatorname{Pf}(S^{(2s)}) =\operatorname{Pf}(P^T S^{(2s)}P)= \operatorname{Pf}\begin{pmatrix} 0&1\\-1&0 \end{pmatrix} \operatorname{Pf}(S^{(2s-2)}) = \operatorname{Pf}(S^{(2s-2)}) = 1,
\]
where the second equality holds by \eqref{eq:Ish1995}, and the last equality holds by the induction hypothesis.

Hence, for even $n$,
\[
 \sum_{0\le j_0<\cdots<j_{n-1}\le N} \det\bigl([y^{j_k}]f_i(y)\bigr)_{0\le i,k\le n-1}
 =\sum_{\substack{J\subseteq\{0,\ldots,N\}\\|J|=n}} \det(\mathsf F_J)\operatorname{Pf}(S_J) =\operatorname{Pf}(\mathsf F S\mathsf F^T)
 =\operatorname{Pf}K,
\]
where the second equality follows from \eqref{eq:IW-minor-summation}.

For odd $n$, let $\boldsymbol 1$ be the column vector of length $N+1$ whose entries are all $1$, and define
\[
 \widetilde{\mathsf F}=\begin{pmatrix}\mathsf F&0\\0&1\end{pmatrix},
 \qquad
 \widetilde S=\begin{pmatrix}S&\boldsymbol 1\\-\boldsymbol 1^T&0\end{pmatrix}.
\]
A minor of $\widetilde{\mathsf F}$ formed by all $n+1$ rows and any $n+1$ columns is $0$ unless it contains the last column of $\widetilde{\mathsf F}$, i.e., its column set is $J\cup\{N+1\}$ for some $J \subseteq \{0,\ldots,N\}$ with $|J|=n$. By the arguments in the even case, we have
\begin{align*}
 \sum_{\substack{J\subseteq\{0,\ldots,N\}\\|J|=n}}
      \det\widetilde{\mathsf F}_{J\cup\{N+1\}}
 &=\operatorname{Pf}
   (\widetilde{\mathsf F}\widetilde S\widetilde{\mathsf F}^{T})
   =\operatorname{Pf}\begin{pmatrix}
      \mathsf F S\mathsf F^T&\mathsf F\boldsymbol 1\\
      -\boldsymbol 1^T\mathsf F^T&0
    \end{pmatrix}
 =\operatorname{Pf}\begin{pmatrix}K&\boldsymbol\ell\\-\boldsymbol\ell^T&0\end{pmatrix},
\end{align*}
where the last equality holds by $\mathsf F\boldsymbol 1=(f_i(1))_{0\le i\le n-1}=\boldsymbol\ell$. Then the lemma follows from
\[
 \det\widetilde{\mathsf F}_{J\cup\{N+1\}}
 =\det\begin{pmatrix}\mathsf F_J&0\\0&1\end{pmatrix}
 =\det\mathsf F_J. \qedhere
\]
\end{proof}

\subsection{Hankel determinant transforms and evaluations}\label{sec:hankel}

For a sequence $(\mu_0,\mu_1,\ldots)$ with generating function $\mu(s)=\sum_{k\ge0}\mu_k s^k$, the Hankel matrix of order $d$ is
\[
 (\mu_{i+j})_{0\le i,j\le d-1}
 =\begin{pmatrix}
 \mu_0&\mu_1&\cdots&\mu_{d-1}\\
 \mu_1&\mu_2&\cdots&\mu_d\\
 \vdots&\vdots&\ddots&\vdots\\
 \mu_{d-1}&\mu_d&\cdots&\mu_{2d-2}
 \end{pmatrix}
 =\left([x^{i+j}] \mu(x)\right)_{0\le i,j\le d-1}.
\]

Let $H(x,y)$ be a bivariate formal power series. Gessel and Xin \cite[Section~4]{GesselXin2006} developed three basic transformation rules for determinants of the form $\det\bigl([x^iy^j]H(x,y)\bigr)_{0\le i,j\le d-1}$. We only give the product rule here: For any formal power series $A(s)$ and $B(s)$ with $A(0)=B(0)=1$, we have
\begin{equation}\label{eq:product-rule}
 \det\bigl([x^iy^j]A(x)B(y)H(x,y)\bigr)_{0\le i,j\le d-1}
 =\det\bigl([x^iy^j]H(x,y)\bigr)_{0\le i,j\le d-1}.
\end{equation}
Indeed, multiplication by $A(x)$ and $B(y)$ corresponds to left and right multiplication of the coefficient matrix, respectively, by triangular matrices with diagonal entries $1$.

The product rule applies to Hankel determinants according to the formula
\[(\mu_{i+j})_{0\le i,j\le d-1} =
 \left([x^iy^j]\frac{x\mu(x)-y\mu(y)}{x-y}\right)_{0\le i,j\le d-1},\]
since
\begin{equation}\label{eq:Hankel-generating}
 \sum_{i,j\ge0}\mu_{i+j}x^iy^j
 =\sum_{k\ge0}\mu_k\frac{x^{k+1}-y^{k+1}}{x-y}
 =\frac{x\mu(x)-y\mu(y)}{x-y}.
\end{equation}

Gessel and Xin's work is motivated by evaluating the Hankel determinants of the generating function of ternary trees
\[
Y(s) = \sum_{k\ge0}\frac1{3k+1}\binom{3k+1}{k}s^k,
\]
which is uniquely determined by the functional equation $Y(s)=1+s Y(s)^3$. Let $Z(s)=Y(s)-1$. Then the compositional inverse of $Z(s)$ is
\[
\tau(s)=s/(1+s)^3,    \qquad Z(\tau(s))=\tau(Z(s))=s.
\]
Combining the product rule and composition rule in \cite{GesselXin2006}, one can obtain the following explicit
matrix identity, which will be used for Pfaffian computation.
\begin{lemma}\label{lem:coefficient-transform}
Let $\tau(y)=y/(1+y)^3$ and let $H(x,y)$ be a formal power series in $x$ and $y$. Define
\[
H_d = \bigl([x^iy^j]H(x,y) \bigr)_{0\le i,j\le d-1}
\]
for $d\ge1$, and let $\mathsf P_d$ be the lower triangular matrix with entries
\[
 (\mathsf P_d)_{ik}=[y^i]\frac{\tau(y)}y\tau(y)^k
 =\begin{cases}
 (-1)^{i-k}\binom{i+2k+2}{i-k},&\mbox{if } i\ge k,\\
 0,&\mbox{if } i<k.
 \end{cases}
\]
Then $\det\mathsf P_d=1$, and
\begin{equation}\label{eq:coefficient-transform}
 \left([x^iy^j]\frac{\tau(x)}x\frac{\tau(y)}y
     H(\tau(x),\tau(y))\right)_{0\le i,j\le d-1}
 =\mathsf P_d H_d\mathsf P_d^T.
\end{equation}
\end{lemma}
\begin{proof}
Since $\mathsf P_d$ is lower triangular with diagonal entries $1$, $\det\mathsf P_d=1$. For \eqref{eq:coefficient-transform}, we write
\[
H(\tau(x),\tau(y)) = \sum_{k, \ell \ge 0} \bigl([x^k y^\ell] H(x,y)\bigr) \tau(x)^k \tau(y)^\ell.
\]
Thus the $(i,j)$-entry on the left-hand side of \eqref{eq:coefficient-transform} is $\sum_{k=0}^i \sum_{\ell=0}^j (\mathsf P_d)_{ik} (H_d)_{k\ell} (\mathsf P_d)_{j\ell}$. Then the lemma follows.
\end{proof}

Now we introduce several auxiliary functions. Define
\begin{equation}\label{eq:Gdelta-definition}
 \delta(x,y)=1-3xy-xy(x+y),\qquad G_u(x,y)=\frac{u+1+x+y}{\delta(x,y)}.
\end{equation}
Then
\[
 \tau(y)-\tau(x)
 =\frac{y(1+x)^3-x(1+y)^3}{(1+x)^3(1+y)^3}
 =\frac{(y-x)\delta(x,y) }{(1+x)^3(1+y)^3}.
\]
Let $R_u(s)=(u+1)Z(s)+Z(s)^2$. Then
\begin{equation}\label{eq:Ruminus}
 R_u(\tau(x))-R_u(\tau(y))=(x-y)(u+1+x+y).
\end{equation}

It follows that
\begin{equation}\label{eq:G-transform}
 G_u(x,y)=\frac{\tau(x)}x\frac{\tau(y)}y
   \frac{R_u(\tau(x))-R_u(\tau(y))}{\tau(x)-\tau(y)},
\end{equation}
and
\begin{equation}\label{eq:Z-transform}
 \frac1{\delta(x,y)}
 =\frac{\tau(x)}x\frac{\tau(y)}y
       \frac{Z(\tau(x))-Z(\tau(y))}{\tau(x)-\tau(y)}.
\end{equation}

We have the following determinant formulas for $v_d$ in terms of $Z(s)$ and $\delta(x,y)$.

\begin{proposition}\label{prop:Z-Hankel-evaluation}
For $d\ge0$,
\begin{equation}\label{eq:Z-Hankel-evaluation}
 \det\bigl([s^{i+j+1}]Z(s)\bigr)_{0\le i,j\le d-1}=v_d,
\end{equation}
and
\begin{equation}\label{eq:delta-Hankel-evaluation}
 \det\bigl([x^iy^j]\delta(x,y)^{-1}\bigr)_{0\le i,j\le d-1}=v_d.
\end{equation}
\end{proposition}

\begin{proof}
For $d=0$, both determinants are $1=v_0$. Assume $d\ge1$ in what follows. By the definition of $Z(s)$, we have $[s^k]Z(s)=\binom{3k+1}{k}/(3k+1)$ for $k\ge1$. Tamm \cite[Theorem~3.1]{Tamm2001} proved that
\[
 \det\bigl([s^{i+j+1}]Z(s)\bigr)_{0\le i,j\le d-1}
 =\prod_{j=1}^d\frac{\binom{6j-2}{2j}}{2\binom{4j-1}{2j}}
 =v_d,
\]
where the last equality is \eqref{eq:VS-number}. This proves \eqref{eq:Z-Hankel-evaluation}. By \eqref{eq:Z-transform} and \eqref{eq:coefficient-transform},
\begin{align*}
 \det \bigl([x^iy^j]\delta(x,y)^{-1}\bigr)_{0\le i,j\le d-1}
 &= \det \bigl(\mathsf P_d\bigl([s^{i+j+1}]Z(s)\bigr)_{0\le i,j\le d-1}\mathsf P_d^T\bigr) \\
 &= \det\bigl([s^{i+j+1}]Z(s)\bigr)_{0\le i,j\le d-1}.
\end{align*}
Then \eqref{eq:delta-Hankel-evaluation} follows from \eqref{eq:Z-Hankel-evaluation}.
\end{proof}

Now we introduce the determinants
\begin{equation}\label{eq:F-definition}
 F_d(u)=\begin{cases}
          1, & \mbox{if } d=0, \\
          \det\bigl([x^iy^j]G_u(x,y)\bigr)_{0\le i,j\le d-1}, & \mbox{if } d \ge 1.
        \end{cases}
\end{equation}
These determinants serve as a central bridge linking the Hankel determinant evaluations to the Pfaffian factorization and the refined VSASM generating functions, making the final evaluation possible.

These determinants are related to known Hankel determinants studied by E\u{g}ecio\u{g}lu, Redmond and Ryavec~\cite{ERR2008}:
\[
D_d(\xi)=\det(a_{i+j}(\xi))_{0\le i,j\le d} \qquad \text{ with } \qquad a_k(\xi)=\sum_{j=0}^k\binom{3k+1-j}{k-j}\xi^j.
\]

\begin{lemma}\label{lem:F-transform}
For $d\ge0$, $F_d(u)=D_d(2-u/2)$.
\end{lemma}

\begin{proof}
For $d=0$, we have $F_0(u)=D_0(2-u/2)=1$.
Assume $d\ge1$ in what follows. For $k\ge0$, define $\mu_k(u)=[s^{k+1}]R_u(s)$. Since $R_u(0)=0$, we apply \eqref{eq:Hankel-generating} with $\mu(s)=R_u(s)/s$ to obtain
\begin{equation}\label{eq:Rvz}
 \frac{R_u(x)-R_u(y)}{x-y}=\sum_{i,j\ge0}\mu_{i+j}(u)x^iy^j.
\end{equation}
By \eqref{eq:F-definition}, \eqref{eq:G-transform}, \eqref{eq:coefficient-transform} and \eqref{eq:Rvz}, we have
\begin{equation}\label{eq:F-Hankel}
 F_d(u)=\det\bigl(\mathsf P_d(\mu_{i+j}(u))_{0\le i,j\le d-1}\mathsf P_d^T\bigr)
       =\det(\mu_{i+j}(u))_{0\le i,j\le d-1}.
\end{equation}

We next show that
\begin{equation}\label{eq:Dtomu}
D_d(\xi) = \det(a_{i+j}(\xi))_{0\le i,j\le d} = \det(\mu_{i+j}(4-2\xi))_{0\le i,j\le d-1}.
\end{equation}
We first determine the generating function of $a_k(\xi)$. For $j\ge0$ and $q\ge1$, applying Lagrange inversion to $(1+Z)^{2j+1}$ gives
\[
 [s^q]Y^{2j+1} = \frac{2j+1}{q}[z^{q-1}](1+z)^{3q+2j} = \frac{2j+1}{3q+2j+1}\binom{3q+2j+1}{q}.
\]
For $q=0$, the first and last expressions in the above are both $1$. We take the differential on both sides of $Y=1+sY^3$ to obtain $\frac{\partial}{\partial s} Y = Y^3 + 3 s Y^2 \frac{\partial}{\partial s} Y$. Thus
\[
\frac{\partial}{\partial s} Y = \frac{Y^3}{1 - 3 s Y^2} = \frac{Y^3}{1 - 3Z/Y } = \frac{Y^4}{Y - 3Z} = \frac{Y^4}{1 - 2Z}.
\]
Hence
\[
 \frac{Y^{2j+2}}{1-2Z}
 =Y^{2j+1}+\frac{3s}{2j+1}\frac{\partial}{\partial s}Y^{2j+1},
\]
and therefore
\[
 [s^q]\frac{Y^{2j+2}}{1-2Z}
 =\left(1+\frac{3q}{2j+1}\right)[s^q]Y^{2j+1}
 =\binom{3q+2j+1}{q}.
\]
Thus the generating function of $a_k(\xi)$ can be written as
\begin{equation}\label{eq:ERR-generating}
 \begin{aligned}
 \mathcal A(s;\xi) &:= \sum_{k \ge 0} a_k(\xi) s^k = \sum_{k \ge 0} \sum_{j=0}^k \binom{3k+1-j}{k-j} \xi^j s^k \\
 &= \sum_{j \ge 0} (\xi s)^j \sum_{k-j \ge 0} \binom{3(k-j) + 2j+1}{k-j} s^{k-j} = \sum_{j\ge0}(\xi s)^j\sum_{q\ge0}\binom{3q+2j+1}{q}s^q \\
 &=\sum_{j\ge0}(\xi s)^j\frac{Y^{2j+2}}{1-2Z} =\frac{Y^2}{(1-2Z)(1-\xi sY^2)} = \frac{Y^3}{(1-2Z)(1+(1-\xi)Z)},
 \end{aligned}
\end{equation}
where the last equality holds by $sY^2=Z/Y$ and $Y = 1 +Z$.

By \eqref{eq:ERR-generating} and $Z=sY^3$,
\[
 \begin{aligned}
 1-\mathcal A(s;\xi)^{-1}
 &=\frac{Y^3-(1-2Z)(1+(1-\xi)Z)}{Y^3}=\frac{(4+\xi)Z+(5-2\xi)Z^2+Z^3}{Y^3}\\
 &=(4+\xi)s+s\bigl((5-2\xi)Z+Z^2\bigr)
 =(4+\xi)s+sR_{4-2\xi}(s).
 \end{aligned}
\]
It follows that
\begin{align*}
\frac{x\mathcal A(x;\xi)-y\mathcal A(y;\xi)}
  {(x-y)\mathcal A(x;\xi)\mathcal A(y;\xi)}
&=\frac{x\mathcal A(y;\xi)^{-1}-y\mathcal A(x;\xi)^{-1}}{x-y}\\
&=1+xy\frac{R_{4-2\xi}(x)-R_{4-2\xi}(y)}{x-y} =1+xy\sum_{i,j\ge0}\mu_{i+j}(4-2\xi)x^iy^j,
\end{align*}
where the last equality holds by \eqref{eq:Rvz} with $u=4-2\xi$. By \eqref{eq:Hankel-generating} with $\mu(s)=\mathcal A(s;\xi)$, we have
\begin{align*}
 D_d(\xi)
 &=\det\left([x^iy^j]\frac{x\mathcal A(x;\xi)-y\mathcal A(y;\xi)}{x-y}\right)_{0\le i,j\le d}
 =\det\left([x^iy^j]\frac{x\mathcal A(x;\xi)-y\mathcal A(y;\xi)}
   {(x-y)\mathcal A(x;\xi)\mathcal A(y;\xi)}\right)_{0\le i,j\le d} \\
 &=\det\begin{pmatrix}
   1&~\\
   ~&(\mu_{i+j}(4-2\xi))_{0\le i,j\le d-1}
 \end{pmatrix}
 =\det(\mu_{i+j}(4-2\xi))_{0\le i,j\le d-1},
\end{align*}
where the second equality holds by $\mathcal A(0;\xi)=1$ and \eqref{eq:product-rule}. This proves \eqref{eq:Dtomu}. Combining this with \eqref{eq:F-Hankel} and taking $\xi=2-u/2$ proves the lemma.
\end{proof}

\begin{proposition}\label{prop:F-evaluation}
Let $v_m$ and $V_m(t)$ be defined in \eqref{eq:VS-number} and \eqref{eq:VS-combinatorial}, respectively. For $d\ge0$,
\begin{equation}\label{eq:F-evaluation}
 t^dF_d(t+t^{-1})=V_{d+1}(t).
\end{equation}
Consequently,
\begin{equation}\label{eq:F-evaluation-at-two}
 F_d(2) = V_{d+1}(1) =v_{d+1}.
\end{equation}
For $0\le k\le2d+1$,
\begin{equation}\label{eq:q-coefficients}
 [t^k]\bigl((1+t)t^dF_d(t+t^{-1})\bigr) = v_d\frac{(2d+1+k)!(4d+2-k)!}{k!(2d+1-k)!(4d+2)!}.
\end{equation}
\end{proposition}
\begin{proof}
For $d=0$, all assertions follow from $F_0(u)=1$, $V_1(t)=1$, and $v_0=v_1=1$. Assume $d\ge1$ in what follows.

Observe that each entry of the determinant $F_d(u)$ is a polynomial in $u$ of degree at most $1$, since
\[
 [x^iy^j]G_u(x,y)
 =[x^iy^j]\frac{1+x+y}{\delta(x,y)}
 +u[x^iy^j]\delta(x,y)^{-1}.
\]
Thus $\deg F_d\le d$, and the leading coefficient only comes from the $u$-term, i.e.,
\[
 [u^d]F_d(u)
 =\det\bigl([x^iy^j]\delta(x,y)^{-1}\bigr)_{0\le i,j\le d-1}
 =v_d,
\]
where the last equality holds by \eqref{eq:delta-Hankel-evaluation}.

Define $\widehat F_d(t)=t^dF_d(t+t^{-1})$ and $\widetilde F_d(t)=(1+t)\widehat F_d(t)$. Since $\deg F_d\le d$, we have
\[
 \widehat F_d(t)
 =\sum_{j=0}^d\bigl([u^j]F_d(u)\bigr)t^{d-j}(1+t^2)^j.
\]
For $0\le j\le d$, the factor $t^{d-j}(1+t^2)^j$ is a polynomial of degree $d+j\le2d$. Thus $\widehat F_d(t)$ is a polynomial of degree at most $2d$, and $\widetilde F_d(t)$ is a polynomial of degree at most $2d+1$. Only the term with $j=d$ contributes to the constant term of $\widehat F_d(t)$, so
\[
 \widehat F_d(0)=\widetilde F_d(0)=[u^d]F_d(u)=v_d.
\]
Next we derive a recursion for computing the other coefficients of $\widetilde F_d(t)$.
By \cite[Theorem~1]{ERR2008},
\begin{equation}\label{eq:D-ODE}
 (\xi-1)(\xi-3)\frac{\partial^2}{\partial \xi^2} D_d(\xi)+
 \bigl(2(d+2)(\xi-3)+3\bigr)\frac{\partial}{\partial \xi} D_d(\xi)
 -3d(d+1)D_d(\xi)=0.
\end{equation}
By Lemma~\ref{lem:F-transform}, we have $F_d(u)=D_d(2-u/2)$. By setting $\xi = 2 - u/2$ in \eqref{eq:D-ODE} and using the chain rule, we obtain
\begin{equation}\label{eq:F-ODE}
 (u^2-4)\frac{\partial^2}{\partial u^2} F_d(u)+((2d+4)u+4d+2)\frac{\partial}{\partial u} F_d(u)-3d(d+1)F_d(u)=0.
\end{equation}
By setting $u=t+t^{-1}$ in \eqref{eq:F-ODE} and using the chain rule again, we further obtain
\[
 t(1-t)\frac{\partial^2}{\partial t^2} \widetilde F_d(t)+(-4d-2-2t)\frac{\partial}{\partial t} \widetilde F_d(t)
 +(2d+1)(2d+2)\widetilde F_d(t)=0.
\]
For $0\le k\le2d$, we compare the coefficients of $t^k$ in the above equation to obtain
\[
 (k+1)(4d+2-k)[t^{k+1}]\widetilde F_d(t) =(2d+1-k)(2d+2+k)[t^k]\widetilde F_d(t).
\]
By iterating this recurrence from $\widetilde F_d(0)=v_d$, we obtain
\[
 \relax[t^k]\widetilde F_d(t) =v_d\prod_{j=0}^{k-1} \frac{(2d+1-j)(2d+2+j)}{(j+1)(4d+2-j)} =v_d\frac{(2d+1+k)!(4d+2-k)!} {k!(2d+1-k)!(4d+2)!}
\]
for $0\le k\le2d+1$. This proves \eqref{eq:q-coefficients}.

The coefficients of $\widehat F_d(t)$ are deduced from those of $\widetilde F_d(t)$. For $0\le j\le2d$, we have
\begin{align*}
 \relax[t^j]\widehat F_d(t)
 &=[t^j]\frac{\widetilde F_d(t)}{1+t}
 =\sum_{k=0}^j(-1)^{j-k}[t^k]\widetilde F_d(t)\\
 &=\frac{v_d}{(4d+2)!}\sum_{k=0}^j(-1)^{j-k}
   \frac{(2d+k+1)!(4d+2-k)!}{k!(2d+1-k)!} =[t^j]V_{d+1}(t).
\end{align*}
The last two equalities follow from \eqref{eq:q-coefficients} and \eqref{eq:VS-refinement}, respectively. Both polynomials $\widehat F_d(t)$ and $V_{d+1}(t)$ have degree at most $2d$, so \eqref{eq:F-evaluation} follows.
\end{proof}

\section{Proof of Conjecture~\ref{conj:Ishikawa-determinant}}\label{sec:Ishikawa-determinant}

We introduce the generating functions
\[
 g_e(x,y)=\sum_{p,q\ge0}\binom{p+q}{2q-p+e}x^py^q
 \qquad(e\in\mathbb Z).
\]
For $g_0$, the terms with $p=0$ contribute $1$, since $\binom{0}{0}=1$ and $\binom{q}{2q}=0$ for $q\ge1$. Then we have
\begin{align*}
 g_0(x,y)
 &=1+\sum_{p\ge1,q\ge0}\binom{p+q}{2q-p}x^py^q =1+\sum_{p\ge1,q\ge0}
 \left[\binom{p+q-1}{2q-p}+\binom{p+q-1}{2q-p-1}\right]x^py^q\\*
 &=1+x\sum_{p,q\ge0}
 \left[\binom{p+q}{2q-p-1}+\binom{p+q}{2q-p-2}\right]x^py^q =1+x\bigl(g_{-1}(x,y)+g_{-2}(x,y)\bigr).
\end{align*}
Analogously, we separate the terms with $p=0$ for $g_1$ and $g_2$, and instead separate the terms with $q=0$ for $g_{-1}$ and $g_{-2}$ to obtain
\begin{align*}
g_{-2}&=y(g_0+g_{-1}),&
g_{-1}&=y(g_1+g_0),&
g_0&=1+x(g_{-1}+g_{-2}),\\
g_1&=x(g_0+g_{-1}),&
g_2&=x(g_1+g_0).
\end{align*}
Solving the above linear system gives
\begin{equation}\label{eq:binomial-generating}
g_{-2}=\frac{y(1+y)}{\delta},\quad g_{-1}=\frac{y(1+x)}{\delta},\quad g_0=\frac{1-xy}{\delta},\quad g_1=\frac{x(1+y)}{\delta},\quad g_2=\frac{x(1+x)}{\delta}.
\end{equation}
Here $\delta=\delta(x,y)$ is defined in \eqref{eq:Gdelta-definition}.

\begin{proof}[Proof of Conjecture~\ref{conj:Ishikawa-determinant}]
For $r=1$, both $\det R_1^{\mathrm o}(t)$ and $V_1(t)$ equal $1$. For $r\ge2$, the first column of $R_r^{\mathrm o}(t)$ is $(1,0,\ldots,0)^T$. Thus
\[
 \det R_r^{\mathrm o}(t) = \det(R_{p+1,q+1}^{\mathrm o})_{0\le p,q\le r-2},
\]
where
\[
 R_{p+1,q+1}^{\mathrm o}
 =(1+t^2)\binom{p+q+1}{2q-p} +t\left[\binom{p+q+1}{2q-p-1} +\binom{p+q+1}{2q-p+1}\right]
\]
by \eqref{eq:Ishikawa-matrix} and the identity $\binom{n}{k} = \binom{n}{n-k}$. We further use the identity $\binom{n}{k} = \binom{n-1}{k} + \binom{n-1}{k-1}$ and the definition of $g_e(x, y)$ to obtain
\begin{align*}
 R_{p+1,q+1}^{\mathrm o} &= [x^py^q]\bigl((1+t^2)(g_0+g_{-1}) + t(g_1+g_0+g_{-1}+g_{-2})\bigr) \\
 &= t[x^py^q]\bigl((1+y)G_{t+t^{-1}}(x,y)\bigr),
\end{align*}
where the second equality holds by \eqref{eq:binomial-generating}. By \eqref{eq:product-rule} with $A(x)=1$ and $B(y)=1+y$, we obtain
\[
 \det R_r^{\mathrm o}(t)= t^{r-1}\det\bigl([x^py^q]G_{t+t^{-1}}(x,y)\bigr)_{0\le p,q\le r-2} = t^{r-1}F_{r-1}(t+t^{-1}) = V_r(t),
\]
where the last two equalities hold by the definition of $F_d(u)$ and \eqref{eq:F-evaluation}, respectively.
\end{proof}

The sixth conjecture of Mills, Robbins and Rumsey \cite{MRR1986} concerns triangular shifted plane partitions. Let $\mathcal B_N$ be the set of arrays $b = (b_{ij})_{1\le i\le j\le N-1}$ whose entries decrease weakly along rows and columns and satisfy $N-i\le b_{ij}\le N$ ($b_{ij} \in \mathbb{N}$). Set $b_{0j}=N$ and $b_{iN}=N-i$. For a particular $b \in \mathcal B_N$, the involution $\gamma$ of Mills, Robbins and Rumsey replaces each entry $b_{ij}$ by
\[
 b'_{ij} =
 \begin{cases}
 b_{i-1,i}+b_{i,i+1}-b_{ij} ,&\mbox{if } i=j,\\
 \min(b_{i-1,j},b_{i,j-1})+\max(b_{i,j+1},b_{i+1,j})-b_{ij},&\mbox{if } i<j \text{ and } j-i \text{ is even}, \\
 b_{ij}, &\mbox{otherwise.}
 \end{cases}
\]
Let $\mathcal B_N^\gamma=\{b\in\mathcal B_N:\gamma(b)=b\}$. Define
\[
 U_2(b)=\sum_{i=1}^{2r-1}(b_{i,i+1}-b_{i,i+2})
                  +\mathbf 1_{\{b_{2r,2r}>1\}}
\]
for $r\ge1$ and $b\in\mathcal B_{2r+1}$, where $\mathbf 1_{\{b_{2r,2r}>1\}}$ equals $1$ if $b_{2r,2r}>1$, and $0$ otherwise. Then we have $\bar U_2(b)=2r-U_2(b)$. In our notation, the sixth conjecture of Mills, Robbins and Rumsey can be written in the following form.

\begin{corollary}[{\cite[Conjecture~6]{MRR1986}}]\label{cor:MRR-six}
For $r\ge1$,
\begin{equation}\label{eq:MRR-six}
 \sum_{b\in \mathcal B_{2r+1}^\gamma}t^{\bar U_2(b)}=V_r(t).
\end{equation}
\end{corollary}
\begin{proof}
For $r\ge2$, we have
\[
 \sum_{b\in\mathcal B_{2r+1}^\gamma}t^{\bar U_2(b)}
 =\det R_r^{\mathrm o}(t)=V_r(t),
\]
where the first equality follows from \cite[Theorem~1.3]{IshikawaII} \footnote{In \cite[Theorem~1.3]{IshikawaII}, the exponent $U_2(b)$ should be $\bar U_2(b)$ or $U_2(b)-2$ as in Remark~\ref{rem:MRR-six}. For example, when $r=2$, the three elements of $\mathcal B_5^\gamma$ have $U_2(b)=2,3,4$, while $\bar U_2(b)=2,1,0$ and $\det R_2^{\mathrm o}(t)=t^2+t+1 $.} and the second from Conjecture~\ref{conj:Ishikawa-determinant}.
In the $r=1$ case, any $b \in \mathcal B_3^\gamma$ satisfies
\[
 2b_{11}= b_{12}+3,\qquad 2b_{22}=b_{12}+1,\qquad  2\le b_{12}\le3, \qquad b_{ij} \in \mathbb{N}.
\]
The unique case is $(b_{11},b_{12},b_{22})=(3,3,2)$. Hence $U_2=2$ and $\bar U_2=0$. Both sides of \eqref{eq:MRR-six} equal $1$. This completes the proof.
\end{proof}

\begin{remark}\label{rem:MRR-six}
We also have
\[
 \sum_{b\in\mathcal B_{2r+1}^\gamma}t^{U_2(b)-2}
 =t^{2r-2}\sum_{b\in\mathcal B_{2r+1}^\gamma}(t^{-1})^{\bar U_2(b)} =t^{2r-2}V_r(t^{-1})=V_r(t),
\]
where the last equality holds by \eqref{eq:VS-reciprocity}.
\end{remark}

\section{Proof of Conjecture~\ref{conj:even-row-refinement}}\label{sec:factorization}

For series $a(\zeta)=\sum_{k\ge0}a_k\zeta^k$ and $b(\zeta)=\sum_{k\ge0}b_k\zeta^k$, define
\[
 W(a,b;x,y)=-\frac{(a(x)-a(y))(b(x)-b(y))}{x-y}.
\]
For each integer $N\ge0$, define
\[
 W_N(a,b)=(w_{ij})_{0\le i,j\le N-1},\qquad w_{ij}=[x^iy^j] W(a,b;x,y).
\]
Clearly $W(a,b;x,y) = - W(a,b;y,x)$, and hence $W_N(a,b)$ is skew-symmetric.

The following lemma is a corollary of Okada's theorem \cite[Theorem~4.7]{Okada1998}.

\begin{lemma}\label{lem:confluent-Pf}
Let $a(\zeta)=\sum_{k\ge1}a_k\zeta^k$ and $b(\zeta)=\sum_{k\ge1}b_k\zeta^k$. Then for $s\ge0$,
\[
 \operatorname{Pf}W_{2s}(a,b)=\det(a_{i+j+1})_{0\le i,j\le s-1} \det(b_{i+j+1})_{0\le i,j\le s-1}.
\]
\end{lemma}

\begin{proof}
For $s=0$, both sides equal $1$. Assume $s\ge1$ in what follows. Let $\boldsymbol z=(z_1,\ldots,z_{2s})$ and $\Delta(\boldsymbol z)=\prod_{1\le i<j\le2s}(z_j-z_i)$. For $h=a$ or $b$, define $\mathsf M_h(\boldsymbol z)$ to be the $2s\times2s$ matrix whose $i$th row is
\[
 (1,z_i,\ldots,z_i^{s-1},h(z_i),z_i h(z_i),\ldots,z_i^{s-1}h(z_i)).
\]
We apply Okada's theorem \cite[Theorem~4.7]{Okada1998} with its parameters $n$ and $m$ both set to $s$ and parameter vectors $(a(z_1),\ldots,a(z_{2s}))$ and $(b(z_1),\ldots,b(z_{2s}))$ to obtain
\begin{equation}\label{eq:OkadaIdentity}
 \operatorname{Pf}\bigl(W(a,b;z_i,z_j)\bigr)_{1\le i,j\le2s}
 =\frac{\det\mathsf M_a(\boldsymbol z)\det\mathsf M_b(\boldsymbol z)}{\Delta(\boldsymbol z)}.
\end{equation}
The Pfaffian and the two determinants are power series in $\boldsymbol z$ that change sign when any $z_i$ and $z_j$ ($i \ne j$) are interchanged. Therefore they vanish whenever $z_i=z_j$, and hence are divisible by $\Delta(\boldsymbol z)$. For any power series $H(\boldsymbol z)$ divisible by $\Delta(\boldsymbol z)$, we have
\[
 \CT_{\boldsymbol z}\frac{H(\boldsymbol z)}{\Delta(\boldsymbol z)}
 =[z_1^0z_2^1\cdots z_{2s}^{2s-1}]H(\boldsymbol z).
\]
Indeed, $\Delta(\boldsymbol z)$ is homogeneous of degree $s(2s-1)$ and $[z_1^0z_2^1\cdots z_{2s}^{2s-1}] \Delta(\boldsymbol z) = 1$, so only the constant term of the power series $H(\boldsymbol z)/\Delta(\boldsymbol z)$ contributes to $[z_1^0z_2^1\cdots z_{2s}^{2s-1}]H(\boldsymbol z)$. 

Dividing both sides of \eqref{eq:OkadaIdentity} by $\Delta(\boldsymbol z)$ and taking constant terms, we obtain
\[
\begin{aligned}
 &\quad[z_1^0z_2^1\cdots z_{2s}^{2s-1}]
   \operatorname{Pf}\bigl(W(a,b;z_i,z_j)\bigr)_{1\le i,j\le2s}\\
 &=\CT_{\boldsymbol z}\left(
   \frac{\det\mathsf M_a(\boldsymbol z)}{\Delta(\boldsymbol z)}
   \frac{\det\mathsf M_b(\boldsymbol z)}{\Delta(\boldsymbol z)}\right)\\
 &=\left(\CT_{\boldsymbol z}\frac{\det\mathsf M_a(\boldsymbol z)}{\Delta(\boldsymbol z)}\right)
         \left(\CT_{\boldsymbol z}\frac{\det\mathsf M_b(\boldsymbol z)}{\Delta(\boldsymbol z)}\right)\\
 &=\bigl([z_1^0z_2^1\cdots z_{2s}^{2s-1}]\det\mathsf M_a(\boldsymbol z)\bigr)
         \bigl([z_1^0z_2^1\cdots z_{2s}^{2s-1}]\det\mathsf M_b(\boldsymbol z)\bigr),
\end{aligned}
\]
where the second equality uses the fact that both $\det\mathsf M_a(\boldsymbol z)/\Delta(\boldsymbol z)$ and $\det\mathsf M_b(\boldsymbol z)/\Delta(\boldsymbol z)$ are power series in $\boldsymbol z$, so the constant term of their product is equal to the product of their constant terms. It remains to prove 
\begin{equation}\label{eq:leftPf}
 [z_1^0z_2^1\cdots z_{2s}^{2s-1}]
 \operatorname{Pf}\bigl(W(a,b;z_i,z_j)\bigr)_{1\le i,j\le2s}
 =\operatorname{Pf}W_{2s}(a,b)
\end{equation}
and
\begin{equation}\label{eq:rightDet}
  [z_1^0z_2^1\cdots z_{2s}^{2s-1}]\det\mathsf M_h(\boldsymbol z) = (-1)^{\binom{s}{2}}\det(h_{i+j+1})_{0\le i,j\le s-1}
\end{equation}
for both $h \in \{a,b\}$.

To prove \eqref{eq:leftPf}, let $(i_1,j_1),\ldots,(i_s,j_s)$ be a pairing of $\{1,\ldots,2s\}$ with $i_\ell<j_\ell$ for $1\le\ell\le s$ and $i_1<\cdots<i_s$. Since each index occurs in exactly one pair, we have
\begin{align*}
 &\quad[z_1^0z_2^1\cdots z_{2s}^{2s-1}]
 \prod_{\ell=1}^s W(a,b;z_{i_\ell},z_{j_\ell})=\prod_{\ell=1}^s\left(
 [z_{i_\ell}^{i_\ell-1}z_{j_\ell}^{j_\ell-1}]W(a,b;z_{i_\ell},z_{j_\ell})
 \right)
 =\prod_{\ell=1}^s w_{i_\ell-1,j_\ell-1}.
\end{align*}
Shifting all indices by $-1$ does not change the sign of any pairing. Summing over all pairings with their signs, we obtain \eqref{eq:leftPf}.

For \eqref{eq:rightDet}, since the $i$th row of $\mathsf M_a(\boldsymbol z)$ depends only on $z_i$, multilinearity of the determinant allows us to take the coefficient of $z_i^{i-1}$ in each row separately. For $1\le i\le2s$ and $0\le q\le s-1$, we have
\[
 [z_i^{i-1}]z_i^q=\begin{cases}
                    1,&\mbox{if } i-1=q,\\
                    0,&\mbox{if } i-1\ne q,
                  \end{cases}
 \qquad [z_i^{i-1}]\bigl(z_i^q a(z_i)\bigr)=a_{i-1-q},
\]
where $a_k=0$ for $k\le0$. The matrix obtained by taking these coefficients has the following block form:
\begin{align*}
 [z_1^0z_2^1\cdots z_{2s}^{2s-1}]\det\mathsf M_a(\boldsymbol z)
 &=\det\begin{pmatrix}
 I_s&(a_{i-j})_{0\le i,j\le s-1}\\
 O&(a_{s+i-j})_{0\le i,j\le s-1}
 \end{pmatrix}\\
 &=\det(a_{s+i-j})_{0\le i,j\le s-1} =(-1)^{\binom{s}{2}}\det(a_{i+j+1})_{0\le i,j\le s-1},
\end{align*}
where the last equality follows by reversing the $s$ columns. The same calculation applies to $\det\mathsf M_b(\boldsymbol z)$. This completes the proof.
\end{proof}

\begin{proposition}\label{prop:Pf-factorization}
Let $v_m$, $\kappa$, $f_i$ and $F_d$ be defined by \eqref{eq:VS-number}, \eqref{eq:pair-double-CT1}, \eqref{eq:even-row-f} and \eqref{eq:F-definition}, respectively. For $m\ge0$,
\begin{equation}\label{eq:Pf-factor-odd}
 \operatorname{Pf}(\kappa(f_i,f_j))_{1\le i,j\le2m}
 =v_m t^m F_m(t + t^{-1}).
\end{equation}
For $m\ge1$,
\begin{equation}\label{eq:Pf-factor-even}
 \operatorname{Pf}(\kappa(f_i,f_j))_{0\le i,j\le2m-1}
 =v_m t^{m-1}F_{m-1}(t + t^{-1}).
\end{equation}
\end{proposition}
\begin{proof}
We first prove \eqref{eq:Pf-factor-odd}. The $m=0$ case follows from the empty Pfaffian convention. For $p,q\ge0$, we have
{\small
\begin{align*}
 \kappa(f_{p+1},f_{q+1})
 &=\CT_z(z-z^{-1})f_{p+1}(z)f_{q+1}(z^{-1})\\
 &=\CT_z(z-z^{-1})z^{p-2q}(1+z)^{p+q}
                  \bigl(1+t^2+t(z+z^{-1})\bigr)\\
 &=(1+t^2)\left[\binom{p+q}{2q-p-1}-\binom{p+q}{2q-p+1}\right]
   +t\left[\binom{p+q}{2q-p-2}-\binom{p+q}{2q-p+2}\right].
\end{align*}
}
By the definition of $g_e(x,y)$ and \eqref{eq:binomial-generating},
\begin{equation}\label{eq:skew-generating}
\begin{aligned}
 \sum_{i,j\ge1}\kappa(f_i,f_j)x^{i-1}y^{j-1}
 &= (1+t^2)(g_{-1}-g_1)+t(g_{-2}-g_2) \\
 &= t\frac{(y-x)(u+1+x+y)}{\delta(x,y)}
 = t (y-x) G_u(x, y),
\end{aligned}
\end{equation}
where $G_u(x,y)$ and $\delta(x,y)$ are defined in \eqref{eq:Gdelta-definition}, and $u=t+t^{-1}$.

Since $Z(\tau(x))=x$ and $Z(\tau(y))=y$, \eqref{eq:G-transform} gives
\[
 (y-x)G_u(x,y)=\frac{\tau(x)}x\frac{\tau(y)}y
   W(Z,R_u;\tau(x),\tau(y)).
\]
Applying \eqref{eq:coefficient-transform} yields
\begin{equation}\label{eq:z-vG}
 \bigl([x^iy^j](y-x)G_u(x,y)\bigr)_{0\le i,j\le2m-1}
 =\mathsf P_{2m} W_{2m}(Z,R_u) \mathsf P_{2m}^{T}.
\end{equation}
By \eqref{eq:skew-generating} and the definition of the Pfaffian, we have
\begin{align*}
\operatorname{Pf}(\kappa(f_i,f_j))_{1\le i,j\le2m}
&= t^m \operatorname{Pf} \bigl([x^iy^j](y-x)G_u(x,y)\bigr)_{0\le i,j\le2m-1}\\
&= t^m \bigl(\det \mathsf P_{2m}\bigr) \bigl(\operatorname{Pf} W_{2m}(Z,R_u)\bigr)
   && \hspace{-0.1em}(\text{by \eqref{eq:z-vG} and \eqref{eq:Ish1995}}) \\
&= t^m \operatorname{Pf} W_{2m}(Z,R_u)
   && \hspace{-0.1em}(\text{by $\det\mathsf P_{2m}=1$}) \\
&= t^m\det([s^{i+j+1}]Z(s))_{0\le i,j\le m-1}F_m(u)
   && \hspace{-0.1em}(\text{by Lemma~\ref{lem:confluent-Pf} and \eqref{eq:F-Hankel}}) \\
&= v_m t^m F_m(t + t^{-1})
   && \hspace{-0.1em}(\text{by \eqref{eq:Z-Hankel-evaluation} and $u=t+t^{-1}$}).
\end{align*}

To prove \eqref{eq:Pf-factor-even}, we expand
$\operatorname{Pf}(\kappa(f_i,f_j))_{0\le i,j\le2m-1}$ along the first row.
Since $f_0=1$ and $f_j(z)$ is divisible by $z^j$,
\[
 \kappa(f_0,f_j)=\CT_z(z-z^{-1})f_j(z^{-1})=[z^1]f_j(z)
 =\begin{cases}
   1, & \mbox{if } j=1, \\
   0, & \mbox{if } j \ge 2.
 \end{cases}
\]
Thus
\[
 \operatorname{Pf}(\kappa(f_i,f_j))_{0\le i,j\le2m-1}
 =\kappa(f_0,f_1)\operatorname{Pf}(\kappa(f_i,f_j))_{2\le i,j\le2m-1}
 =\operatorname{Pf}(\kappa(f_i,f_j))_{2\le i,j\le2m-1},
\]
where the cofactor of $\kappa(f_0,f_1)$ has positive sign. For $m=1$, both sides of \eqref{eq:Pf-factor-even} equal $1$, since $v_1=F_0(u)=1$. Assume $m\ge2$ in what follows.

By \eqref{eq:skew-generating}, we have
\[
 t^{-1}\kappa(f_{p+2},f_{q+2})=[x^{p+1}y^{q+1}](y-x)G_u(x,y)
\]
for any $p,q \ge 0$. By the definition of $G_u(x,y)$,
\[
u+1+x+y=(1-xy(3+x+y))G_u(x,y),
\]
and hence
\[
(y-x)G_u(x,y)
 =(y-x)(u+1+x+y)+xy(y-x)(3+x+y)G_u(x,y).
\]

The first term has no monomial $x^\alpha y^\beta$ with $\alpha,\beta\ge1$, because
\[
(y-x)(u+1+x+y)=(u+1)(y-x)+y^2-x^2.
\]
Therefore $[x^{p+1}y^{q+1}](y-x)(u+1+x+y)=0$ for all $p,q\ge0$, and
\[
 t^{-1}\kappa(f_{p+2},f_{q+2})
 =[x^py^q](y-x)(3+x+y)G_u(x,y).
\]
Consequently,
\[
 \sum_{p,q\ge0} \kappa(f_{p+2},f_{q+2})x^py^q
 = t (y-x)(3+x+y)G_u(x,y)
 = t \frac{\tau(x)}x\frac{\tau(y)}y
   W(R_u,R_2;\tau(x),\tau(y)),
\]
where the last equality holds by \eqref{eq:Ruminus} and \eqref{eq:G-transform}. By \eqref{eq:coefficient-transform}, \eqref{eq:Ish1995}, and Lemma~\ref{lem:confluent-Pf},
we obtain
\begin{align*}
\operatorname{Pf}(\kappa(f_i,f_j))_{0\le i,j\le2m-1}
&= \operatorname{Pf}(\kappa(f_i,f_j))_{2\le i,j\le2m-1}
 = \operatorname{Pf} (\kappa(f_{p+2},f_{q+2}))_{0\le p,q\le 2m-3} \\
&= \operatorname{Pf}\bigl(t\mathsf P_{2m-2} W_{2m-2}(R_u,R_2)\mathsf P_{2m-2}^{T}\bigr)
 = t^{m-1} \operatorname{Pf} W_{2m-2}(R_u,R_2) \\
&= t^{m-1} F_{m-1}(u)F_{m-1}(2).
\end{align*}
Since $u=t+t^{-1}$ and $F_{m-1}(2)=v_m$ by \eqref{eq:F-evaluation-at-two}, this proves
\eqref{eq:Pf-factor-even}.
\end{proof}

\begin{proof}[Proof of Conjecture~\ref{conj:even-row-refinement}]
The conjecture follows from Propositions~\ref{prop:even-row-Pf}, \ref{prop:F-evaluation}, and~\ref{prop:Pf-factorization}.
\end{proof}

\section{Proofs of Theorem~\ref{thm:signed-determinant} and Conjecture~\ref{conj:signed}}
\label{sec:signed}
Recall
\[
 E_{n,m} = \sum_{\pi\in\mathcal P_{n,m}}(-1)^{|\pi|}.
\]
Ishikawa \cite{IshikawaI} treated the cases $m=0,1,3$. We use Lemma~\ref{lem:minor-sum} to obtain a determinant formula for any $m\ge1$ as stated in Theorem~\ref{thm:signed-determinant}.

\begin{proof}[Proof of Theorem~\ref{thm:signed-determinant}]
Clearly, $E_{0,m}=1$. Assume $n\ge1$ in what follows. Let $\lambda$ be a shape with at most $n$ columns, and let $\lambda'_1, \lambda'_2, \ldots,\lambda'_n$ be its column lengths, allowing zeros. Set $j_k=\lambda'_{n-k}+k$ for $0\le k\le n-1$. Then
\[
j_{k+1}-j_k=\lambda'_{n-k-1}-\lambda'_{n-k}+1\ge1,
\]
so $j_0 < j_1 < \cdots < j_{n-1}$. We assign weight $x_\ell$ to each entry $\pi_{ab}=\ell>0$. The weight of a plane partition is the product of all the weights of its parts. By setting $t_\ell = 1$ and $x_\ell=(-1)^\ell$ in \cite[Lemma~7.1]{IshikawaI}, we have
\begin{equation}\label{eq:shapesum}
\sum_{\substack{\pi\in\mathcal P_{n,m}\\ \pi\text{ of shape }\lambda}}
(-1)^{|\pi|}
=\det\bigl([y^{j_k}]\omega_i(y)\bigr)_{0\le i,k\le n-1},
\end{equation}
where
\[
 \omega_i(y)=y^i\prod_{\ell=1}^{m+i}(1+(-1)^\ell y).
\]
Since $\deg\omega_i=m+2i\le m+2n-2$, we have $[y^{j_{n-1}}]\omega_i(y) = 0$ for every $i$ whenever $j_{n-1}>m+2n-2$. Hence the determinant in \eqref{eq:shapesum} vanishes in this case; that is, the sum over plane partitions of shape $\lambda$ with $j_{n-1}>m+2n-2$ is $0$.

Let $\mathsf F := (\mathsf F_{ij})_{0\le i\le n-1, 0\le j\le m+2n-2}$ be the matrix with entries $\mathsf F_{ij}=[y^j]\omega_i(y)$. For each remaining shape $\lambda$, the sum in \eqref{eq:shapesum} equals the minor of $\mathsf F$ on columns $j_0 < j_1 < \cdots < j_{n-1}$. Conversely, each choice of columns $j_0 < j_1 < \cdots < j_{n-1}$ determines a unique shape $\lambda$ by $\lambda'_{n-k}=j_k-k$. Therefore,
\[
 E_{n,m}=\sum_{0\le j_0<\cdots<j_{n-1}\le m+2n-2}
              \det(\mathsf F_{i,j_k})_{0\le i,k\le n-1}.
\]
By Lemma~\ref{lem:minor-sum}, we obtain
\[
 E_{n,m}=
 \begin{cases}
 \operatorname{Pf}K,&\text{if } n\text{ is even},\\[1mm]
 \displaystyle\operatorname{Pf}\begin{pmatrix}K&\boldsymbol 0\\
 \boldsymbol 0^T&0\end{pmatrix}=0, &\text{if } n\text{ is odd},
 \end{cases}
\]
where $K=(L(\omega_i,\omega_j))_{0\le i,j\le n-1}$ with $L$ as defined in \eqref{eq:L-definition}. In the odd case, the last row and column vanish because $\omega_i(1)=0$ for every $i$ when $m\ge1$. Hence $E_{2r+1,m}=0$.
   
It remains to evaluate $\operatorname{Pf}K$ when $n=2r$ with $r\ge1$. Let $c=\lfloor m/2\rfloor$ and $\psi_a(z)=z^a(1-z)^{a+c}$. Then
\[
\frac{\omega_{2a}(y)}{\psi_a(y^2)} = \begin{cases}
                    1, & \mbox{if } m=2c, \\
                   1-y, & \mbox{if } m=2c+1,
                 \end{cases}
\qquad\text{and}\qquad
\frac{\omega_{2a+1}(y)}{\psi_a(y^2)} = \begin{cases}
                   y(1-y), & \mbox{if } m=2c, \\
                   y(1-y^2), & \mbox{if } m=2c+1.
                 \end{cases}
\]

When $m=2c$, each $\omega_{2a+1}(y)=y(1-y)\psi_a(y^2)$ is a linear combination of the polynomials $y^{2j+1}(1-y)$. When $m=2c+1$, each $\omega_{2a}(y)=(1-y)\psi_a(y^2)$ is a linear combination of the polynomials $y^{2j}(1-y)$. Since $L(y^i, y^j) = \operatorname{sgn} (j - i)$, a direct calculation gives
\[
L \bigl( y^{2j+\epsilon} (1-y), y^{2k+\epsilon} (1-y) \bigr)=0
\qquad(\epsilon\in\{0,1\},\ j,k\ge0).
\]
By bilinearity, it follows that $K_{2a+1,2b+1}=0$ when $m$ is even and $K_{2a,2b}=0$ when $m$ is odd. Hence every nonzero term in the expansion of $\operatorname{Pf} K$ pairs each even index with an odd index.

Let $\mathsf B= (B_{a,b})_{0\le a,b\le r-1}$, where $B_{a,b} = K_{2a,2b+1}$. We claim that $\operatorname{Pf}K = \det\mathsf B$. In each nonzero term of the expansion of $\operatorname{Pf} K$, let $2\mathfrak{s}(a)+1$ denote the odd index paired with $2a$ for a particular $a$, where $\mathfrak{s}$ is a permutation of $\{0,1,\ldots,r-1\}$. By counting inversions, one checks that
\[
 \operatorname{sgn}((0,2\mathfrak{s}(0)+1,\;2,2\mathfrak{s}(1)+1,\;\ldots,\;
   2r-2,2\mathfrak{s}(r-1)+1)) = \operatorname{sgn}(\mathfrak{s}).
\]
Then
\[
 E_{2r,m}=\operatorname{Pf}K
 = \sum_{\mathfrak{s}}\operatorname{sgn}(\mathfrak{s}) \prod_{a=0}^{r-1}K_{2a,\,2\mathfrak{s}(a)+1}
 =\sum_{\mathfrak{s}}\operatorname{sgn}(\mathfrak{s}) \prod_{a=0}^{r-1} \mathsf B_{a,\mathfrak{s}(a)}
 =\det\mathsf B.
\]

Let $\delta_{jk}$ denote the Kronecker delta. For $m=2c$ with $c\ge1$, we use $L(y^{2j},y^{2k+1}(1-y)) = -\delta_{j,k+1}$ and $[z^k]\psi_a(z)=(-1)^{k-a}\binom{a+c}{k-a}$ to obtain
\[
\begin{aligned}
 \mathsf B_{ab}
 &=-\sum_{k\ge0}[z^{k+1}]\psi_a(z)[z^k]\psi_b(z)
 =(-1)^{a+b}\sum_{k\ge0} \binom{a+c}{2a+c-k-1}\binom{b+c}{k-b}\\
 &=(-1)^{a+b}\sum_\ell \binom{a+c}{2a-b+c-1-\ell}\binom{b+c}{\ell}
 =(-1)^{a+b}\binom{a+b+2c}{2a-b+c-1},
\end{aligned}
\]
where the last equality follows from Vandermonde's convolution. Analogously, using $L(y^{2j}(1-y),y^{2k+1})=\delta_{j,k}$, we obtain
\[
 \mathsf B_{ab}
 =\sum_{k\ge0}[z^k]\psi_a(z)[z^k]\bigl((1-z)\psi_b(z)\bigr)
 =(-1)^{a+b}\binom{a+b+2c+1}{2a-b+c}
\]
for $m=2c+1$ with $c\ge0$. In conclusion,
\begin{align*}
 E_{2r,m}=\det\mathsf B
 &=\det\left((-1)^{a+b}
      \binom{a+b+m}{2a-b+\lceil m/2\rceil-1}\right)_{0\le a,b\le r-1}\\
 &=\det\left(
      \binom{a+b+m}{2a-b+\lceil m/2\rceil-1}\right)_{0\le a,b\le r-1},
\end{align*}
where the last equality follows by multiplying row $j$ and column $j$ by $-1$ for each odd $j$ with $1\le j\le r-1$. This proves the theorem.
\end{proof}

\begin{proof}[Proof of Conjecture~\ref{conj:signed}]
When $n$ is odd, both sides of \eqref{eq:signed-two} and \eqref{eq:signed-four} vanish by Theorem~\ref{thm:signed-determinant}. When $n$ is even, we obtain
\[
E_{2r,2}
 =\det\left(\binom{a+b+2}{2a-b}\right)_{0\le a,b\le r-1}
 =2^{1-r}\prod_{k=1}^{r-1}
 \frac{(2k+6)_k(2k+7/2)_{k-1}}
      {(k)_k(k+7/2)_{k-1}}
\]
for $r\ge1$, where $(a)_k =\prod_{j=0}^{k-1}(a+j)$, $(a)_0=1$, and the second equality was proved by Mills, Robbins and Rumsey \cite[p.~53]{MRR1987} (see also \cite[equation~(1.1)]{AndrewsBurge1993}). Thus
\[
 \frac{E_{2r+2,2}}{E_{2r,2}}
 =\frac{(2r+6)_r(2r+7/2)_{r-1}}{2(r)_r(r+7/2)_{r-1}}
 = 3\frac{(6r+4)!(3r+5)!(2r+1)!(2r+3)!(r+1)!}
 {(4r+3)!(4r+6)!(3r+3)!(2r)!(r+2)!}.
\]
Then \eqref{eq:signed-two} follows from $E_{2,2}=E_{0,2}=1$ and
$E_{2r,2} = \prod_{i=0}^{r-1} E_{2i+2,2}/E_{2i,2}$.

For \eqref{eq:signed-four}, the first row of the matrix in the determinant formula for $E_{n,2}$ is $(1,0,\ldots,0)$ for every even $n$. Expanding $E_{2r+2,2}$ along its first row gives
\[
 E_{2r+2,2}
 =\det\left(\binom{a+b+2}{2a-b}\right)_{1\le a,b\le r}
 =\det\left(\binom{a+b+4}{2a-b+1}\right)_{0\le a,b\le r-1}
 =E_{2r,4}.
\]
This completes the proof.
\end{proof}

\subsection*{Acknowledgements}
Guoce Xin was partially supported by the National Natural Science Foundation of China (No.~12571355). Chen Zhang was partially supported by the National Natural Science Foundation of China (No.~12601634), and the Postdoctoral Fellowship Program and China Postdoctoral Science Foundation (No.~BX20250066).

\subsection*{AI declaration}
The initial proof was completely produced by ChatGPT (GPT-6 Astra, OpenAI). The authors have verified and simplified the argument, rewritten the exposition, and take full responsibility for the mathematical content of this paper.


\begin{thebibliography}{99}
\bibitem{AndrewsBurge1993}
G. E. Andrews and W. H. Burge, \emph{Determinant identities}, Pacific J. Math. 158 (1993), 1--14.

\bibitem{Cayley1849}
A. Cayley, \emph{Sur les d\'eterminants gauches}, J. Reine Angew. Math. 38 (1849), 93--96.

\bibitem{Cayley1852}
A. Cayley, \emph{On the theory of permutants}, Cambridge and Dublin Math. J. 7 (1852), 40--51.

\bibitem{ERR2008}
\"O. E\u{g}ecio\u{g}lu, T. Redmond and C. Ryavec, \emph{Almost product evaluation of Hankel determinants}, Electron. J. Combin. 15 (2008), \# R6.

\bibitem{GesselXin2006}
I. M. Gessel and G. Xin, \emph{The generating function of ternary trees and continued fractions}, Electron. J. Combin. 13 (2006), \# R53.

\bibitem{IshikawaI}
M. Ishikawa, \emph{On refined enumerations of totally symmetric self-complementary plane partitions I}, \href{https://arxiv.org/abs/math/0602068v2}{arXiv:math/0602068v2} (2006).

\bibitem{IshikawaII}
M. Ishikawa, \emph{On refined enumerations of totally symmetric self-complementary plane partitions II}, \href{https://arxiv.org/abs/math/0606082v2}{arXiv:math/0606082v2} (2006).

\bibitem{IshikawaWakayama1995RIMS}
M. Ishikawa and M. Wakayama, \emph{Minor summation formula and applications, discrete Fourier transforms}, RIMS K\^oky\^uroku 933 (1995), 85--104.

\bibitem{Kuperberg2002}
G. Kuperberg, \emph{Symmetry classes of alternating-sign matrices under one roof}, Ann. of Math. 156 (2002), 835--866.

\bibitem{MRR1986}
W. H. Mills, D. P. Robbins and H. Rumsey, Jr., \emph{Self-complementary totally symmetric plane partitions}, J. Combin. Theory Ser. A 42 (1986), 277--292.

\bibitem{MRR1987}
W. H. Mills, D. P. Robbins and H. Rumsey, Jr., \emph{Enumeration of a symmetry class of plane partitions}, Discrete Math. 67 (1987), 43--55.

\bibitem{Okada1998}
S. Okada, \emph{Applications of minor summation formulas to rectangular-shaped representations of classical groups}, J. Algebra 205 (1998), 337--367.

\bibitem{RazumovStroganov2004}
A. V. Razumov and Yu. G. Stroganov, \emph{Refined enumerations of some symmetry classes of alternating-sign matrices}, Theoret. Math. Phys. 141 (2004), 1609--1630.

\bibitem{Schur1911}
I. Schur, \emph{\"Uber die Darstellung der symmetrischen und der alternierenden Gruppe durch gebrochene lineare Substitutionen}, J. Reine Angew. Math. 139 (1911), 155--250.

\bibitem{Stanley2023}
R. P. Stanley, \emph{Enumerative Combinatorics}, Vol.~2, second edition, Cambridge Studies in Advanced Mathematics 208, Cambridge University Press, Cambridge, 2023.

\bibitem{Tamm2001}
U. Tamm, \emph{Some aspects of Hankel matrices in coding theory and combinatorics}, Electron. J. Combin. 8 (2001), \# A1.

\end{thebibliography}
\end{document}